\documentclass[11pt,a4paper,reqno]{amsart}
\usepackage{amsmath,amssymb,amsthm}
\usepackage[margin=25mm]{geometry}
\newcommand{\C}{\mathbb C}
\newcommand{\Z}{\mathbb Z}
\newcommand{\D}{\mathcal D}
\newcommand{\g}{\mathfrak g}
\newcommand{\G}{\widehat{\mathfrak g}}
\newcommand{\lie}{\mathfrak l}
\newcommand{\slf}{\mathfrak{sl}_{\mathrm{fin}}}
\newcommand{\eps}{\varepsilon}
\newcommand{\id}{\mathrm{id}}
\newcommand{\E}{\mathcal E}
\newtheorem{theorem}{Theorem}[section]
\newtheorem{lemma}[theorem]{Lemma}
\newtheorem{proposition}[theorem]{Proposition}
\numberwithin{equation}{section}
\title[Quasifinite modules for polynomial ideals]{Quasifinite modules for polynomial ideals of differential operators on the circle}
\author{Haibo Chen}
\address{School of Science, Jimei University, Xiamen, Fujian 361021, China}
\email{hypo1025@jmu.edu.cn}
\author{Yang Chen}
\address{School of Science, Jimei University, Xiamen, Fujian 361021, China}
\email{chenyang1729@hotmail.com}
\author{Yongtao Liu}
\address{School of Mathematical Sciences, Tongji University, Shanghai 200092, China; Key Laboratory of Intelligent Computing and Applications (Tongji University), Ministry of Education}
\email{2211178@tongji.edu.cn}
\author{Yucai Su}
\address{School of Science, Jimei University, Xiamen, Fujian 361021, China}
\email{yucaisu@jmu.edu.cn}
\thanks{This work was supported by the National Natural Science Foundation of China under grant 12671036.}
\begin{document}
\begin{abstract}
Let $\D$ be the algebra of differential operators on the circle and $D=x\,d/dx$. For any nonzero polynomial $p$, we prove that every graded-simple quasifinite module over $\D p(D)$ or its standard central extension is simple. Those which are neither highest- nor lowest-weight modules are precisely the simple quotients of natural modules and the restricted duals of these quotients. This generalizes the classifications for ${\mathcal W}_{1+\infty}$ and ${\mathcal W}_\infty$ to arbitrary polynomial ideals.
\end{abstract}
\maketitle
\section{Introduction}

Let $\D$ be the Lie algebra of differential operators on the circle
$\C[x,x^{-1}]$. It has a natural $\Z$-gradation
\[
\D=\bigoplus_{k\in\Z}x^k\C[D],\qquad D=x\frac d{dx},
\]
where $Dx=x(D+1)$. For a nonzero polynomial $p\in\C[u]$, consider the
polynomial ideal
\[
\g_p=\D p(D)=\bigoplus_{k\in\Z}\g_k,\qquad
\g_k=x^kp(D)\C[D].
\]
Regarded as a Lie algebra under the commutator, $\g_p$ is a graded
subalgebra of $\D$. We denote by $\widehat\D$ and $\G_p$ the standard one-dimensional
central extensions of $\D$ and $\g_p$, respectively, and write  $C$ for the central element. Thus
$\G_k=\g_k$ for $k\ne0$ and $\G_0=\g_0\oplus\C C$.

The algebra $\D$ is closely related to the well-known
${\mathcal W}$-infinity Lie algebras ${\mathcal W}_{1+\infty}$ and ${\mathcal W}_\infty$.
In fact $\widehat\D$ and $\G_p$ are precisely the ${\mathcal W}$-infinity Lie algebras ${\mathcal W}_{1+\infty}$ and
${\mathcal W}_{\infty,p}$ (and in particular ${\mathcal W}_{\infty,1}={\mathcal W}_{1+\infty}=\widehat\D$ and ${\mathcal W}_{\infty,u}={\mathcal W}_\infty$), see, e.g., \cite{AFMO}.
Quasifinite
representations over ${\mathcal W}$-infinity Lie algebras  have been studied extensively. Kac and Radul
\cite{KR} classified quasifinite highest-weight modules over  $\widehat\D$. Polynomial ideals and their
highest-weight representations were subsequently considered by
Awata, Fukuma, Matsuo and Odake \cite{AFMO}, and by Kac and Liberati
\cite{KL}. For $p=1$ (i.e., for the algebra ${\mathcal W}_{1+\infty}$), the classification of simple quasifinite
modules was obtained by Su \cite{Su1,Su2}; see also the classification
of simple cuspidal modules in \cite[Theorem 4.1]{GLZ}. The case
$p=u$ (i.e., the case for the algebra ${\mathcal W}_\infty$) was treated by Su and Xin \cite[Theorem 1.1]{SX}. In
particular, the case $\deg p=1$ can be reduced to this case by a
translation of $D$, which is compatible with the standard central
extension \cite[formula following (6.7)]{KR2}.

The purpose of the present paper is to give a classification of  graded-simple
quasifinite modules over $\G_p$ for an arbitrary nonzero polynomial
$p$. 
When we study representations of a Lie algebra of this kind, as pointed in \cite{KL,KR},
 we
encounter the difficulty that though the Lie algebra is $\Z$-graded, the graded subspaces are still infinite
dimensional, thus the study of quasifinite modules is a nontrivial problem.
One observes that the representation theory of the Virasoro algebra has played an extremely important  
role in the classification of simple quasifinite
modules over ${\mathcal W}_{1+\infty},\,{\mathcal W}_\infty$ (both of which contain a Virasoro subalgebra).
However, in general ${\mathcal W}_{\infty,p}$ does not contain a Virasoro subalgebra 
(noting from \cite{AFMO} that ${\mathcal W}_{\infty,p}$ contains a Virasoro subalgebra if and only if the  nonzero polynomial $p$ has degree ${\rm deg\,}p\le1$), the classification of  graded-simple
quasifinite modules over $\G_p$ is a highly nontrivial problem.
One of the main difficulties for $\deg p>1$ is that the roots of $p$ may
have multiplicities, and distinct roots may belong to the same coset
of $\Z$. These features affect both the structure of the natural
modules and the reduction of quasifinite modules to uniformly bounded
ones. We take them into account by using the polynomial ideal
$p\C[u]$ and the evaluation functionals at the roots and regular
points of $p$.

We first recall the natural modules. For $\alpha\in\C$, let
\[
 A_{\alpha,p}=\bigoplus_{j\in\Z}\C v_j,\qquad
 \deg v_j=j,
\]
with action
\[
 x^kF(D)v_j=F(\alpha+j)v_{j+k},\qquad Cv_j=0,
 \qquad F\in p\C[u].
\]
Put
\[
 T_{\alpha,p}=\operatorname{span}\{v_j:p(\alpha+j)=0\},
 \qquad
 L_{\alpha,p}=A_{\alpha,p}/T_{\alpha,p}.
\]
The submodule $T_{\alpha,p}$ is trivial. The quotient
$L_{\alpha,p}$ is the natural simple module associated with the coset
$\alpha+\Z$. We write $M^\vee$ for the restricted dual of a
quasifinite graded module $M$, where
\[
 (M^\vee)_j=(M_{-j})^*,\qquad
 (X\varphi)(v)=-\varphi(Xv).
\]

Here are the main results. Throughout the paper, a graded module
$M=\bigoplus_{j\in\Z}M_j$ is called \emph{quasifinite} if every
homogeneous component $M_j$ is finite-dimensional, and
\emph{uniformly bounded} if
$\sup_{j\in\Z}\dim M_j<\infty$. We say that $M$ is
\emph{graded-simple} if it has no nonzero proper graded submodules.

\begin{theorem}
Every nonzero graded-simple quasifinite $\G_p$-module is simple.
Up to a shift of grading, every such module is one of the following:
\begin{itemize}
\item[(i)] the one-dimensional trivial module;
\item[(ii)] a nontrivial simple quasifinite highest-weight module;
\item[(iii)] a nontrivial simple quasifinite lowest-weight module;
\item[(iv)] $L_{\alpha,p}$ or $L_{\alpha,p}^\vee$, for
$\alpha\in\C/\Z$.
\end{itemize}
These four classes are mutually disjoint, and the modules in {\rm(iv)}
are pairwise nonisomorphic. For $\g_p$, the same statement holds
with central charge zero.
\end{theorem}

The highest- and lowest-weight modules in this theorem are described
in Section~5. The remaining modules are controlled by the following
bound.

\begin{theorem}
Let $M$ be a graded-simple quasifinite $\G_p$-module which is
neither a highest-weight nor a lowest-weight module. Then
\[
 \dim M_j\le \sum_{i=0}^{s_p}\dim M_i
 \qquad(j\in\Z),
\]
where $s_p$ is the largest integer $s\ge0$ for which $p$ has
$s$ consecutive roots in a coset of $\Z$, in the sense specified
below. Moreover, the width $s_p+1$ is optimal.
\end{theorem}

More precisely, if $Z(p)$ denotes the set of roots of $p$, set
\[
s_p=\max\bigl(\{0\}\cup
\{r\in\Z_{>0}:\alpha,\alpha+1,\ldots,\alpha+r-1\in Z(p)
\text{ for some }\alpha\in\C\}\bigr).
\]
In particular, $s_p$ depends on the distinct roots of $p$, rather
than on their multiplicities.

\begin{theorem}
Up to a shift of grading, every nonzero graded-simple uniformly
bounded $\G_p$-module is isomorphic to exactly one of
\[
 \C_{\mathrm{triv}},\qquad L_{\alpha,p},\qquad
 L_{\alpha,p}^\vee\qquad(\alpha\in\C/\Z).
\]
Each of these modules is simple, the central element $C$ acts
trivially, and every nonzero homogeneous component is
one-dimensional.
\end{theorem}

The proof is divided into four parts. In Section~2 we establish
some properties of the polynomial ideal $\g_p$, its central
extension, and the coefficient operators associated with a
quasifinite module. In Section~3 we show that a graded-simple
quasifinite module which is not a highest- or lowest-weight module
is uniformly bounded, and obtain the bound above. In Section~4 we
classify graded-simple uniformly bounded modules by reducing their actions to
representations of direct sums of finitary special linear Lie
algebras. Finally, in Section~5 we describe the highest- and
lowest-weight modules and complete the proof of the classification.

\section{Preliminaries}
For $F,G\in\C[u]$, the relation $Dx=x(D+1)$ gives
\[
(x^iF(D))(x^jG(D))=x^{i+j}F(D+j)G(D).
\]
For $F,G\in p\C[u]$, the bracket in $\G_p$ is
\begin{gather*}
[x^iF(D),x^jG(D)]=x^{i+j}\bigl(F(D+j)G(D)-G(D+i)F(D)\bigr)+\Psi(x^iF,x^jG)C,\\
\Psi(x^iF,x^{-i}G)=\sum_{s=-i}^{-1}F(s)G(s+i)\qquad(i>0),
\end{gather*}
where $\Psi$ is skew-symmetric and vanishes when $i+j\ne0$ or $i=j=0$. This is the restriction of the standard cocycle of $\D$ \cite{KR}.
\begin{lemma}
For integers $i,j$ with $i+j\ne0$, let
\[h_{i,j}(u)=\gcd\bigl(p(u+i),p(u+j)\bigr),\]
where the gcd is chosen monic. Then
\[[\G_i,\G_j]=x^{i+j}p(D)h_{i,j}(D)\C[D].\]
In particular, if $T$ is a positive integer with $2T>|\rho-\sigma|$ for all $\rho,\sigma\in Z(p)$, then
\[[\G_{-T},\G_{T+r}]=\G_r\qquad(r>0).\]
\end{lemma}
\begin{proof}
Since $i+j\ne0$, the central term vanishes and $[\G_i,\G_j]=[\g_i,\g_j]$, where the latter bracket is taken in $\D$. For $X\in\g_i$ and $Y\in\g_j$, we have $XD\in\g_i$, $DY\in\g_j$, and
\[[XD,Y]-[X,DY]=[D,YX]=(i+j)YX.\]
Thus $\g_j\g_i\subseteq[\g_i,\g_j]$, whence
\[[\g_i,\g_j]=\g_i\g_j+\g_j\g_i=x^{i+j}p(D)\bigl(p(D+j)\C[D]+p(D+i)\C[D]\bigr).\]
Bézout's identity proves the first assertion. For $i=-T$ and $j=T+r$, the polynomials $p(u-T)$ and $p(u+T+r)$ are coprime, since a common zero would give two roots of $p$ at distance $2T+r$.
\end{proof}
\begin{proposition}
For every integer $K\ge1$,
\[\G_p=\operatorname{span}\{[X,Y]:X\in\G_i,\ Y\in\G_j,\ i\ge K,\ j\le-K\}.\]
Consequently, both $\g_p$ and $\G_p$ are perfect, and the standard central extension is nonsplit.
\end{proposition}
\begin{proof}
Fix an integer $K\ge1$ and set $W_K=\sum_{i\ge K,\,j\le-K}[\G_i,\G_j]$. Let $d=\deg p$ and $a_d$ be the leading coefficient of $p$. If a vector-valued polynomial in $n$ takes values in $W_K$ for all sufficiently large integers $n$, then all its coefficients belong to $W_K$, as is seen by passing to the quotient $\G_p/W_K$. For $n\ge K$, the bracket
\begin{gather*}
[x^np(D),x^{-n}p(D)]=p(D)\bigl(p(D-n)-p(D+n)\bigr)+\beta_p(n)C,\\
\beta_p(n)=\sum_{s=-n}^{-1}p(s)p(s+n),
\end{gather*}
belongs to $W_K$. By the power-sum formulas applied to $\beta_p(n)=\sum_{s=0}^{n-1}p(s-n)p(s)$, the polynomial $\beta_p(n)$ has degree $2d+1$ and leading coefficient $a_d^2\int_0^1(t-1)^dt^d\,dt\ne0$. Comparing the coefficients of $n^{2d+1}$ modulo $W_K$ gives $C\in W_K$.

Now fix $t\in\Z$ and $0\ne q\in\C[u]$, and choose an integer $N>\deg q$. For all sufficiently large $n$, the bracket $[x^np(D)q(D),x^{t-n}p(D)D^N]$ belongs to $W_K$. Since $C\in W_K$, we also have
\[
 x^tp(D)\bigl(p(D+t-n)q(D+t-n)D^N-p(D+n)(D+n)^Nq(D)\bigr)\in W_K.
\]
Comparing the coefficients of $n^{d+N}$ modulo $W_K$ gives $x^tp(D)q(D)\in W_K$, since the first term has degree $d+\deg q<d+N$ and the coefficient of $n^{d+N}$ in the displayed polynomial is $-a_dx^tp(D)q(D)$. Hence $W_K=\G_p$. Thus $\G_p$ and its quotient $\g_p$ are perfect. A split extension $\g_p\oplus\C C$ cannot be perfect, so the extension is nonsplit.
\end{proof}
Taking the homogeneous component of degree zero in Proposition 2.2, we obtain
\[\G_0=\sum_{k\ge K}[\G_k,\G_{-k}]\qquad(K\ge1).\]
It follows that a subspace invariant under all nonzero homogeneous components is a submodule. Likewise, a linear map which intertwines all nonzero homogeneous components intertwines the full $\G_p$-action. Moreover, every finite-dimensional graded $\G_p$-module has zero action, since all homogeneous components of sufficiently large absolute degree act by zero and Proposition 2.2 applies.

For a quasifinite graded $\G_p$-module $M=\bigoplus_{j\in\Z}M_j$ with action $\rho$, put $\kappa=\max\{1,\deg p-1\}$ and define
\[T_{k,j}(f)=\rho(x^kp(D)f(D))|_{M_j}\qquad(f\in\C[u],\ k\ne0).\]
\begin{lemma}
For each $k\ne0$ and $j\in\Z$, there is a nonzero polynomial $Q_{k,j}$ such that
\[ Q_{k,j}\C[u]\subseteq\ker T_{k,j},\qquad \deg Q_{k,j}\le\kappa(\dim M_j)(\dim M_{j+k}).\]
\end{lemma}
\begin{proof}
Fix $k\ne0$ and $j$. If $T_{k,j}=0$, take $Q_{k,j}=1$. Otherwise choose $q\in p\C[u]$ of degree $\kappa+1$ and put $a(u)=q(u+k)-q(u)$, which has degree $\kappa$. The commutator with $q(D)$ defines an endomorphism $L$ of $\operatorname{im} T_{k,j}$ by
\[ L(X)=\rho(q(D))|_{M_{j+k}}X-X\rho(q(D))|_{M_j}.\]
Then $L(T_{k,j}(f))=T_{k,j}(af)$. If $\chi$ is the characteristic polynomial of $L$, then Cayley--Hamilton gives
\[ T_{k,j}\bigl(\chi(a)f\bigr)=\chi(L)T_{k,j}(f)=0\qquad(f\in\C[u]).\]
Thus $Q_{k,j}=\chi(a)$ is nonzero and satisfies $Q_{k,j}\C[u]\subseteq\ker T_{k,j}$, with
\[\deg Q_{k,j}=\kappa\dim\operatorname{im} T_{k,j}\le\kappa(\dim M_j)(\dim M_{j+k}).\qedhere\]
\end{proof}
It follows from the Chinese remainder theorem and Lemma 2.3 that there is a unique finitely supported expansion
\begin{equation}
T_{k,j}(f)=\sum_{b\in\C}\sum_{s\ge0}f_s(b)A_{k,j}(b,s),\qquad A_{k,j}(b,s)\in\operatorname{Hom}_{\C}(M_j,M_{j+k}),
\end{equation}
where $f_s(b)=f^{(s)}(b)/s!$ and $A_{k,j}(b,s)$ vanishes unless $(u-b)^{s+1}\mid Q_{k,j}$. The functionals $f\mapsto f_s(b)$, for $b\in\C$ and $s\ge0$, are linearly independent. In particular, if $\dim M_j\le r$ for all $j$, then $A_{k,j}(b,s)=0$ for $s\ge m=\kappa r^2$.
\begin{lemma}
Restricted duality preserves graded simplicity and uniform boundedness of quasifinite graded modules, and the canonical map $M\to(M^\vee)^\vee$ is an isomorphism of graded modules. If $M_j$ is one-dimensional with $\G_0$-character $\lambda$, then $(M^\vee)_{-j}$ has character $-\lambda$.
\end{lemma}
\begin{proof}
Since $(M^\vee)_j=(M_{-j})^*$ and each $M_j$ is finite-dimensional, uniform boundedness is preserved and the canonical map $M\to(M^\vee)^\vee$ is an isomorphism of graded modules. Taking annihilators gives an inclusion-reversing bijection between the graded submodules of $M$ and $M^\vee$, so graded simplicity is preserved. The character formula follows directly from the definition of the dual action.
\end{proof}
\section{Reduction to uniformly bounded modules}
For a subset $J\subseteq\Z$, put $\G_J=\bigoplus_{k\in J}\G_k$
and $M_J=\bigoplus_{j\in J}M_j$. Intervals and inequalities in subscripts
specify the corresponding subsets of $\Z$.

\begin{lemma}
Let $M$ be a quasifinite graded $\G_p$-module, $v\in M_j$, and $a\ge1$ an integer. If
\[x^\ell p(D)v=0\qquad(a\le\ell\le a+s_p),\]
then $\G_{\ge K}v=0$ for some $K>0$. If instead $x^{-\ell}p(D)v=0$ for $a\le\ell\le a+s_p$, then $\G_{\le-K}v=0$ for some $K>0$.
\end{lemma}
\begin{proof}
By Lemma 2.3, for $m>0$,
\[I_m=\{f\in\C[u]:T_{m,j}(fg)v=0\text{ for all }g\in\C[u]\}\]
is a nonzero ideal with monic generator $P_m$. For $a\le\ell\le a+s_p$, set $E_m=Z(P_m)$ and $k=m+\ell$. The elements $x^\ell p(D)$ and $x^mp(D)P_m(D)f(D)$ kill $v$, so their bracket gives
\[
T_{k,j}\bigl(p(u+m)P_m(u)f(u)-p(u+\ell)P_m(u+\ell)f(u+\ell)\bigr)v=0\qquad(f\in\C[u]).
\]
Taking $f$ in the ideals $(P_k(u-\ell))$ and $(P_k(u))$, respectively, gives
\[
P_k(u)\mid p(u+m)P_m(u)P_k(u-\ell),\quad
P_k(u)\mid p(u+\ell)P_m(u+\ell)P_k(u+\ell).
\]
If $E_k\ne\varnothing$, choose $b_-,b_+\in E_k$ with least and greatest real parts, respectively. By the choice of $b_-$ and $b_+$, we obtain, respectively,
\begin{gather*}
p(b_-+k-\ell)\ne0\implies b_-\in E_{k-\ell},\qquad
p(b_++\ell)\ne0\implies b_++\ell\in E_{k-\ell}.
\end{gather*}
For $k>0$, put
\[ L_k=\min_{b\in E_k}\operatorname{Re}(b),\qquad
U_k=\max_{b\in E_k}\bigl(\operatorname{Re}(b)+k\bigr),\]
with $L_k=+\infty$ and $U_k=-\infty$ when $E_k=\varnothing$. If $k>a+s_p$ and $E_k\ne\varnothing$, the definition of $s_p$ ensures that each of the sets $\{b_-+k-\ell:a\le\ell\le a+s_p\}$ and $\{b_++\ell:a\le\ell\le a+s_p\}$ contains a nonroot of $p$. The preceding implications therefore give
\[ L_k\ge\min_{a\le\ell\le a+s_p}L_{k-\ell},\qquad
U_k\le\max_{a\le\ell\le a+s_p}U_{k-\ell}\qquad(k>a+s_p).\]
Set $L=\min\{0,L_1,\ldots,L_{a+s_p}\}$ and $U=\max\{0,U_1,\ldots,U_{a+s_p}\}$. By induction, $L_k\ge L$ and $U_k\le U$ for all $k>0$. If $E_k\ne\varnothing$, then $k\le U_k-L_k\le U-L$. Hence $\G_{\ge K}v=0$ for any integer $K>U-L$. Applying the same argument with $T_{-k,j}(f(-u))$ and $p(-u)$, we obtain $\G_{\le-K}v=0$ for some $K>0$.
\end{proof}
\begin{lemma}[{\rm cf.\ \cite[Lemma 2.2]{SX}}]
Let $M=\bigoplus_{j\in\Z}M_j$ be a graded-simple quasifinite $\G_p$-module. If a nonzero homogeneous vector is annihilated by $\G_{\ge K}$ for some $K>0$, then $M$ is a highest-weight module. If instead a nonzero homogeneous vector is annihilated by $\G_{\le-K}$ for some $K>0$, then $M$ is a lowest-weight module.
\end{lemma}
\begin{proof}
Let $W$ be the space of vectors annihilated by $\G_{\ge N}$ for some $N>0$.
This space is graded. If $\G_{\ge N}w=0$ and $X\in\G_d$, then
$Y(Xw)=[Y,X]w+X(Yw)=0$ for any $Y\in\G_n$ with $n,n+d\ge N$.
Thus $W$ is a nonzero graded submodule, so $W=M$.

After shifting the grading, we may assume $M=U(\G_p)v$, where $v\in M_0$, $\G_{\ge K}v=0$ and $K\ge2$. In the PBW order, place factors of degrees $1,\ldots,K-1$ first, those of nonpositive degree next, and those of degree at least $K$ last. Then $M$ is spanned by vectors $X_1\cdots X_rw$ with $w$ and the $X_i$ homogeneous, $\deg w\le0$, and $1\le\deg X_i<K$. If such a vector is nonzero and has nonnegative degree, the first nonnegative degree reached by applying the factors to $w$ from right to left lies in $[0,K)$. Hence
\[ M_{[0,\infty)}=U(\G_{(0,\infty)})M_{[0,K)}.\]
Since $M_{[0,K)}$ is finite-dimensional, we may choose a positive integer $T$ such that $\G_{\ge T}M_{[0,K)}=0$ and $2T>|\rho-\sigma|$ for all $\rho,\sigma\in Z(p)$. As $\G_{\ge T}$ is an ideal of $\G_{(0,\infty)}$, we obtain $\G_{\ge T}M_{[0,\infty)}=0$. For $w\in M_n$ with $n\ge T$, both $w$ and $\G_{-T}w$ have nonnegative degree. By Lemma 2.1,
\[\G_rw=[\G_{-T},\G_{T+r}]w=0\qquad(r>0).\]
Choose $n\ge T$ with $M_n\ne0$ if possible. Otherwise, let $n$ be maximal such that $M_n\ne0$. In either case, $\G_{(0,\infty)}M_n=0$. By graded simplicity, any common eigenvector of $\G_0$ in $M_n$ generates $M$ as a highest-weight module. The lowest-weight case follows by reversing the grading.
\end{proof}
\begin{proof}[Proof of Theorem 1.2]
For $j<0$ or $j>s_p$, consider the map
\[ M_j\longrightarrow\bigoplus_{i=0}^{s_p}M_i,\qquad
v\longmapsto\bigl(x^{i-j}p(D)v\bigr)_{i=0}^{s_p}.\]
A vector in its kernel is killed by the elements $x^{i-j}p(D)$, whose $s_p+1$ degrees are consecutive, all positive for $j<0$ and all negative for $j>s_p$. By Lemma 3.1, $\G_{\ge K}v=0$ if $j<0$, or $\G_{\le-K}v=0$ if $j>s_p$, for some $K>0$. A nonzero kernel vector would therefore make $M$ a highest- or lowest-weight module by Lemma 3.2, contrary to the hypothesis. The map is injective, giving the stated bound. For $0\le j\le s_p$ the bound is immediate. The same argument applies to $\g_p$ by letting $C$ act as zero.

For optimality, choose $\alpha\in\C$ such that $p(\alpha+i)=0$ for $0\le i<s_p$ and $p(\alpha+s_p)\ne0$. By the defining action, every nonzero homogeneous vector generates $L_{\alpha,p}$, so it is graded-simple. Its cofinite support excludes both highest and lowest weights. Since $(L_{\alpha,p})_i=0$ for $0\le i<s_p$ but $\dim(L_{\alpha,p})_{s_p}=1$, a shorter interval of consecutive degrees cannot give the bound for all grading shifts of this module.
\end{proof}
\section{Uniformly bounded modules}
For a cofinite subset $I\subseteq\Z$, let $\slf(I)$ be the Lie algebra of traceless finitary matrices indexed by $I$, with $\deg e_{ab}=a-b$. Given a family $(I_\sigma)_{\sigma\in\Sigma}$ of such sets, put
\[\lie=\bigoplus_{\sigma\in\Sigma}\slf(I_\sigma).\]
Write $V_\sigma$ for the natural module of the $\sigma$-summand and $V_\sigma^*$ for its restricted dual, with the other summands acting trivially. Their standard basis vectors have degrees $\deg v_a=a$ and $\deg v_a^*=-a$, respectively.

For $\mathfrak{sl}(\infty)$, Grantcharov and Penkov \cite{GP} classified the simple weight modules with uniformly bounded weight multiplicities. Penkov and Serganova \cite[Theorem 3.7]{PS} proved semisimplicity for integrable weight modules with finite-dimensional weight spaces relative to a splitting Cartan subalgebra. The bound in the following theorem is on the dimensions of the homogeneous components.
\begin{theorem}
Let $M$ be a graded $\lie$-module with $\dim M_j\le r$ for all $j\in\Z$, where $r$ is a positive integer. Then
\[ M\simeq T\oplus\bigoplus_{\sigma\in\Sigma}(V_\sigma\otimes U_\sigma^+)
\oplus\bigoplus_{\sigma\in\Sigma}(V_\sigma^*\otimes U_\sigma^-)\]
as a graded $\lie$-module, where $T$ is a trivial graded $\lie$-module and $U_\sigma^\pm$ are finite-dimensional graded vector spaces with trivial $\lie$-action satisfying
\[\sum_\sigma\bigl(\dim U_\sigma^++\dim U_\sigma^-\bigr)\le r.\]
\end{theorem}
\begin{proof}
Since each $I_\sigma$ is cofinite, we may choose, in every summand, distinct $a,b,c\in I_\sigma$ with $a+c=2b$. The element $e_{ab}e_{cb}\in U(\lie)$ has degree zero and satisfies $[h_{ab},e_{ab}e_{cb}]=3e_{ab}e_{cb}$, where $h_{ab}=e_{aa}-e_{bb}$. Thus it sends the generalized $h_{ab}$-eigenspace of eigenvalue $\lambda$ in $M_j$ into that of eigenvalue $\lambda+3$. If its $r$th power were nonzero on $M_j$, there would be $r+1$ distinct such eigenvalues, contrary to $\dim M_j\le r$. Since $[e_{ab},e_{cb}]=0$, we obtain $e_{ab}^re_{cb}^r\in\operatorname{Ann}_{U(\lie)}M$. Using $[e_{ac},e_{ab}]=0$ and $[e_{ac},e_{cb}]=e_{ab}$, the derivation rule gives
\[(\operatorname{ad}e_{ac})^r(e_{ab}^re_{cb}^r)=r!\,e_{ab}^{2r}.\]
Since the annihilator is stable under the adjoint action, $e_{ab}^{2r}\in\operatorname{Ann}_{U(\lie)}M$. It is also stable under $\exp(\operatorname{ad}e_{ij})$, as $\operatorname{ad}e_{ij}$ is locally nilpotent on $U(\lie)$. For distinct indices $i,j$ in a summand, the automorphism
\[\exp(\operatorname{ad}e_{ij})\exp(-\operatorname{ad}e_{ji})\exp(\operatorname{ad}e_{ij})\]
interchanges $i,j$ on the matrix units up to signs. Since finite permutations act transitively on ordered pairs of distinct indices in each summand, $e_{ij}^{2r}M=0$ for every root vector $e_{ij}$. For any root $\mathfrak{sl}_2$-subalgebra $\mathfrak s=\langle e,f,h\rangle$ and any homogeneous vector $v$, the PBW theorem gives
\[U(\mathfrak s)v=\operatorname{span}\{f^ah^be^cv:0\le a,c<2r,\ b\ge0\}.\]
Since $\deg h=0$ and the exponents of $e$ and $f$ are bounded, these vectors lie in finitely many homogeneous components. Hence the cyclic module is finite-dimensional. Finite-dimensional $\mathfrak{sl}_2$ theory implies that $h$ is diagonalizable on each such cyclic module and that every simple constituent has highest weight at most $2r-1$, since $e^{2r}M=0$. Consequently the commuting operators $h_{ab}$ are simultaneously diagonalizable on each $M_j$. Write $M^\mu$ for the weight space of weight $\mu$.

Represent a Cartan weight $\mu$ by coordinates $(\mu_{\sigma,a})_{a\in I_\sigma}$ with $\mu(h_{ab})=\mu_{\sigma,a}-\mu_{\sigma,b}$, modulo a common additive constant on each summand. The preceding highest-weight bound gives
\[\mu_{\sigma,a}-\mu_{\sigma,b}\in\Z,\qquad|\mu_{\sigma,a}-\mu_{\sigma,b}|\le2r-1.\]
Fixing one index in each summand shows that only finitely many coordinate values occur there. Since $I_\sigma$ is infinite, some value occurs infinitely often. Subtracting this value from all coordinates on the summand leaves their differences unchanged, so we may assume that infinitely many coordinates are zero and all coordinates are integers. Let $D_M\in\operatorname{End}_{\C}(M)$ be the grading operator, defined by $D_M|_{M_j}=j\,\id_{M_j}$. For distinct $a,b\in I_\sigma$, the relations $[D_M,e_{ab}]=(a-b)e_{ab}$ and $[h_{ab},e_{ab}]=2e_{ab}$, together with the corresponding relations for $e_{ba}$, show that $D_M-\frac{a-b}{2}h_{ab}$ commutes with the root $\mathfrak{sl}_2$-subalgebra. For a nonzero $v\in M_j$ of weight $\mu$, the operator $W_{ab}=\exp(e_{ab})\exp(-e_{ba})\exp(e_{ab})$ sends $v$ to a nonzero vector of weight $(a\,b)\mu$, obtained from $\mu$ by interchanging the coordinates at $a$ and $b$, and preserves the eigenvalue of $D_M-\frac{a-b}{2}h_{ab}$. Hence $W_{ab}v$ is homogeneous of degree $j'$ satisfying
\[j'-\frac{a-b}{2}(\mu_{\sigma,b}-\mu_{\sigma,a})=j-\frac{a-b}{2}(\mu_{\sigma,a}-\mu_{\sigma,b}),\]
so $j'-j=(b-a)(\mu_{\sigma,a}-\mu_{\sigma,b})$.

Suppose that two coordinates of $\mu$, possibly on different summands, have nonzero values $d,e$. By cofiniteness, for any positive integer $N$, we can choose two intervals
\[\{a,a+1,\ldots,a+N-1\}\subseteq I_\sigma,\qquad\{b,b+1,\ldots,b+N-1\}\subseteq I_\tau,\]
which are disjoint if $\sigma=\tau$. Since each summand has infinitely many zero coordinates, a finite Weyl permutation places $d,e$ at $a,b$ in the respective intervals and zeros at all their other positions. Replacing the original weight vector by its image, we may assume that $\mu_{\sigma,a}=d$, $\mu_{\tau,b}=e$, and that the remaining coordinates in the two intervals are zero. Let $n$ be the degree of this vector, and write $\eps_{\sigma,c}$ for the weight of $v_c\in V_\sigma$. For $0\le s,t<N$, applying the transpositions $(a\ \ a+s)$ and $(b\ \ b+t)$ in the respective summands (with the identity understood for a zero shift) gives a nonzero homogeneous vector of weight
\[\mu+d(\eps_{\sigma,a+s}-\eps_{\sigma,a})+e(\eps_{\tau,b+t}-\eps_{\tau,b})\]
and degree $n+ds+et$. These $N^2$ weights are pairwise distinct: their coordinates agree outside the two intervals, but differ within them, so they cannot differ by a common additive constant on any summand. Their degrees lie in an integer interval of length $(|d|+|e|)(N-1)$, since $d,e$ are integers. As nonzero vectors of distinct weights are linearly independent and $\dim M_j\le r$, we obtain
\[N^2\le r\bigl(1+(|d|+|e|)(N-1)\bigr),\]
which is impossible for sufficiently large $N$. Hence at most one coordinate is nonzero across all summands. If the unique nonzero coordinate has value $m$ at $a$, with $|m|\ge2$, then for any $b\ne a$ in the same summand the weights
\[(m+1)\eps_a-\eps_b,\qquad(m-1)\eps_a+\eps_b\]
cannot occur, as both have two nonzero coordinates (the summand subscript is suppressed). Thus $e_{ab}$ and $e_{ba}$ annihilate $M^{m\eps_a}$, whereas their commutator $h_{ab}$ acts on it by $m\ne0$, a contradiction. The only possible weights are therefore $0$ and $\pm\eps_a$.

The zero weight space $T=M^0$ is trivial, since the root weights $\eps_a-\eps_b$ do not occur in $M$. On the positive weights of a fixed summand, $e_{ab}$ acts only from $M^{\eps_b}$ to $M^{\eps_a}$. The relation $[e_{ab},e_{ba}]=h_{ab}$ gives
\[e_{ab}e_{ba}|_{M^{\eps_a}}=\id,\qquad e_{ba}e_{ab}|_{M^{\eps_b}}=\id,\]
while $[e_{ab},e_{bc}]=e_{ac}$ gives $e_{ab}e_{bc}=e_{ac}$ on $M^{\eps_c}$ for pairwise distinct $a,b,c$. On the negative weights, $-e_{ba}$ maps $M^{-\eps_b}$ to $M^{-\eps_a}$, and these maps satisfy the same inverse and composition identities by the same commutator relations. Root vectors in other summands annihilate these weight spaces, since adding their roots would give weights outside $\{0,\pm\eps_a\}$. Fix $o\in I_\sigma$ and set
\[(U_\sigma^+)_t=M^{\eps_o}\cap M_{t+o},\qquad (U_\sigma^-)_t=M^{-\eps_o}\cap M_{t-o}.\]
The maps $v_a\otimes u\mapsto e_{ao}u$ and $v_a^*\otimes u\mapsto-e_{oa}u$ for $a\ne o$, and $v_o\otimes u\mapsto u$, $v_o^*\otimes u\mapsto u$ for $a=o$, are graded bijections onto the respective weight spaces by the inverse identities. They intertwine the root-vector actions by the composition identities and the Cartan actions by their weights. Hence they give graded $\lie$-module isomorphisms
\[V_\sigma\otimes U_\sigma^+\simeq\bigoplus_{a\in I_\sigma}M^{\eps_a},\qquad
V_\sigma^*\otimes U_\sigma^-\simeq\bigoplus_{a\in I_\sigma}M^{-\eps_a}.\]
Together with $T$, these weight spaces exhaust $M$, giving the asserted decomposition. Each homogeneous basis vector of $(U_\sigma^+)_t$ (resp.\ $(U_\sigma^-)_t$) contributes one dimension in every degree of $t+I_\sigma$ (resp.\ $t-I_\sigma$). These sets are cofinite in $\Z$. Any $r+1$ such basis vectors among all multiplicity spaces would therefore contribute $r+1$ independent vectors in some common homogeneous component, contrary to $\dim M_j\le r$. This proves that the multiplicity spaces are finite-dimensional and establishes the asserted bound.
\end{proof}
Let $M=\bigoplus_j M_j$ be a graded $\G_p$-module with $\dim M_j\le r$ for all $j$, where $r\ge1$ is an integer, and set $m=r^2\max\{1,\deg p-1\}$. Call $b\in\C$ regular if $p(b)\ne0$ and singular otherwise. Let $\nu_b$ be the multiplicity of $b$ as a root of $p$ if $p(b)=0$, and set $\nu_b=0$ otherwise. For $F=pf$, put $F_s(b)=F^{(s)}(b)/s!$. Since $p(u)/(u-b)^{\nu_b}$ is a unit modulo $(u-b)^N$ for every positive integer $N$, the coefficients $f_s(b)$ and $F_{\nu_b+s}(b)$ ($0\le s<N$) determine one another. Hence, by the Chinese remainder theorem, the functionals $F\mapsto F_s(b)$ ($s\ge\nu_b$) on $p\C[u]$ are linearly independent. Applying this change of coordinates to (2.1) with $N=m$ and taking the direct sum over $j$ gives the unique expansion
\begin{equation}
\rho(x^kF(D))=\sum_b\sum_{s=\nu_b}^{\nu_b+m-1}F_s(b)E_{b+k,b}^{[s]},\qquad k\ne0,
\end{equation}
which is finite on each $M_j$. For $a-b\in\Z\setminus\{0\}$ and $s\ge\nu_b$, the operator $E_{ab}^{[s]}$ has degree $a-b$, with $E_{ab}^{[s]}=0$ for $s\ge\nu_b+m$. For each $O\in\C/\Z$, choose $\alpha\in O$ and identify $I_O=O\setminus Z(p)$ with a cofinite subset of $\Z$ by $a\mapsto a-\alpha$. Thus $\deg v_a=a-\alpha$ and $\deg v_a^*=\alpha-a$ in Theorem 4.1. For distinct $a,b\in I_O$, put
\[E_{ab}=E_{ab}^{[0]},\qquad H_{ab}=[E_{ab},E_{ba}].\]
\begin{lemma}
For defined coefficient operators with $(a,b)\ne(d,c)$,
\begin{equation}
[E_{ab}^{[s]},E_{cd}^{[t]}]=\delta_{bc}E_{ad}^{[s+t]}-\delta_{ad}E_{cb}^{[s+t]},
\end{equation}
where terms with vanishing Kronecker deltas are omitted. Moreover, $e_{ab}\mapsto E_{ab}$ defines a graded representation of $\lie=\bigoplus_{O\in\C/\Z}\slf(I_O)$, and
\begin{equation}
[H_{ab},E_{cd}^{[s]}]=(\delta_{ac}-\delta_{ad}-\delta_{bc}+\delta_{bd})E_{cd}^{[s]}.
\end{equation}
\end{lemma}
\begin{proof}
Write $k=a-b$ and $\ell=c-d$. Suppose first that $k+\ell\ne0$. By (4.1),
\[
[\rho(x^kF(D)),\rho(x^\ell G(D))]
=\sum_{v,w}\sum_{i,j}F_i(v)G_j(w)[E_{v+k,v}^{[i]},E_{w+\ell,w}^{[j]}].
\]
On the other hand, the bracket formula, (4.1) and the Leibniz rule give
\[
\rho([x^kF(D),x^\ell G(D)])=
\sum_v\sum_{i,j}(F_i(v+\ell)G_j(v)-F_i(v)G_j(v+k))E_{v+k+\ell,v}^{[i+j]}.
\]
In both sums we omit terms with inadmissible indices. On a fixed component $M_n$, the two products on the left pass through $M_{n+\ell}$ and $M_{n+k}$, respectively. Thus only finitely many Taylor coefficients occur on either side by (4.1). The Chinese remainder theorem allows us to prescribe these coefficients of $F$ and $G$ independently. Comparing the coefficient of $F_s(b)G_t(d)$ gives
\[
[E_{ab}^{[s]},E_{cd}^{[t]}]=\delta_{b,d+\ell}E_{d+k+\ell,d}^{[s+t]}
-\delta_{d,b+k}E_{b+k+\ell,b}^{[s+t]}.
\]
This is (4.2), with the truncation convention. If $k+\ell=0$ and $(a,b)\ne(d,c)$, then $b\ne c$ and $a\ne d$. Choose a regular $u\in(c+\Z)\setminus\{a,b,c,d\}$. The nonzero total degree case gives $E_{cd}^{[t]}=[E_{cu}^{[0]},E_{ud}^{[t]}]$. Since $k+c-u=d-u\ne0$ and $k+u-d=u-c\ne0$, the same case gives $[E_{ab}^{[s]},E_{cu}^{[0]}]=[E_{ab}^{[s]},E_{ud}^{[t]}]=0$. The Jacobi identity now gives $[E_{ab}^{[s]},E_{cd}^{[t]}]=[E_{ab}^{[s]},[E_{cu}^{[0]},E_{ud}^{[t]}]]=0$, proving (4.2).

For distinct regular $a,b,u$ on one orbit, the Jacobi identity and (4.2) give
\[ H_{au}=[[E_{ab},E_{bu}],E_{ua}]=H_{ab}+H_{bu}.\]
To prove (4.3), choose such a regular $u$ outside $\{a,b,c,d\}$. Expanding $[[E_{au},E_{ua}],E_{cd}^{[s]}]$ by the Jacobi identity and using (4.2) gives
\[[H_{au},E_{cd}^{[s]}]=(\delta_{ac}-\delta_{ad})E_{cd}^{[s]}.\]
Now $H_{ab}=H_{au}-H_{bu}$ gives (4.3). In particular, $[H_{ab},H_{cd}]=0$ by the cancellation of opposite root weights. Together with $H_{ab}=-H_{ba}$, these are the defining matrix relations for the asserted graded representation.
\end{proof}
\begin{lemma}
The trivial submodule $T_{\alpha,p}$ is the largest proper submodule of $A_{\alpha,p}$, and both $L_{\alpha,p}$ and $L_{\alpha,p}^\vee$ are simple. As ungraded modules, $L_{\alpha,p}\simeq L_{\beta,p}$ if and only if $\alpha-\beta\in\Z$, and likewise for their restricted duals. Moreover, $L_{\alpha,p}\not\simeq L_{\beta,p}^\vee$ for all $\alpha,\beta\in\C$.
\end{lemma}
\begin{proof}
It follows directly from the definition that $T_{\alpha,p}$ is a trivial submodule. Suppose a submodule contains a vector $v$ whose component at a regular point $a=\alpha+j$ is nonzero. By polynomial interpolation, there exists $F\in p\C[u]$ such that $F(D)v$ is a nonzero multiple of $v_j$. Since $p(a)\ne0$, the operators $x^kp(D)$ then give every basis vector of $A_{\alpha,p}$. This proves the submodule assertion and the simplicity of $L_{\alpha,p}$. By Lemma 2.4, $L_{\alpha,p}^\vee$ is graded-simple. For each regular point $a$, define $\lambda_a\in\g_0^*$ by $\lambda_a(F(D))=F(a)$ for $F\in p\C[u]$. As $a$ ranges over the regular points of $\alpha+\Z$, the $\g_0$-weights of $L_{\alpha,p}$ and $L_{\alpha,p}^\vee$ are $\lambda_a$ and $-\lambda_a$, respectively. By polynomial interpolation, the evaluation functionals $\lambda_a$ at distinct regular points are linearly independent. Hence every submodule of $L_{\alpha,p}^\vee$ is graded, and $L_{\alpha,p}^\vee$ is simple. These weights also determine the coset $\alpha+\Z$ and distinguish the two families. Conversely, changing the representative of the coset merely reindexes the basis and shifts the grading.
\end{proof}
\begin{proof}[Proof of Theorem 1.3]
By Theorem 4.1, $M$ has a graded decomposition indexed by $O\in\C/\Z$, with Cartan weights $0,\pm\eps_a$. Put
\[\eps_a^{\mathrm{reg}}=\begin{cases}\eps_a,&a\text{ regular},\\0,&a\text{ singular}.\end{cases}\]
By (4.3), the Cartan weight of $E_{ab}^{[s]}$ is $\eps_a^{\mathrm{reg}}-\eps_b^{\mathrm{reg}}$. Suppose $U_O^+\ne0$ for some orbit $O$ and consider the positive summand $V_O\otimes U_O^+$. By the possible Cartan weights and the coefficient weights, we can write $E_{ab}^{[s]}=e_{ab}\otimes B_{ab,s}$ for distinct $a,b\in I_O$, where $B_{ab,s}$ has degree zero. Taking brackets with $E_{ca}$ and $E_{bd}$ in (4.2) gives $B_{cb,s}=B_{ab,s}=B_{ad,s}$ for pairwise distinct regular indices. Thus $B_{ab,s}$ depends only on $s$; write it as $B_s$. The same chain relation gives $B_sB_t=B_{s+t}$, while $B_0=1$ and $B_m=0$. Consequently, with $B_O=B_1$,
\[E_{ab}^{[s]}=e_{ab}\otimes B_O^s\qquad\text{on }V_O\otimes U_O^+,\qquad B_O^m=0.\]
Choose a nonzero homogeneous $u\in\ker B_O$ and put $e_a=v_a\otimes u$ for $a\in I_O$. Then $V=\bigoplus_{a\in I_O}\C e_a$ is a graded natural $\slf(I_O)$-module, up to a shift. All positive-level regular coefficients on $O$ kill $V$, and regular coefficients on other orbits vanish by their weights. For any admissible coefficient $E_{xy}^{[t]}$, choose a regular point $q$ on the orbit of $x,y$ outside $\{x,y,a\}$. By (4.2),
\[E_{xy}^{[t]}=[E_{xq}^{[0]},E_{qy}^{[t]}].\]
By their weights, $E_{xq}^{[0]}e_a=0$, and $E_{qy}^{[t]}e_a=0$ unless $y=a$. In the latter case, $E_{qa}^{[t]}e_a=0$ for $t>0$ by the vanishing of positive-level regular coefficients. Hence
\[E_{xy}^{[t]}e_a=0\qquad\text{unless }y=a\text{ and }t=0.\]
For a singular point $c\in O$, put $z_c=E_{ca}^{[0]}e_a$ using any regular $a\in O$. This is independent of $a$: for distinct regular $a,b$,
\[E_{ca}^{[0]}e_a=[E_{ca}^{[0]},E_{ab}]e_b=E_{cb}^{[0]}e_b.\]
Given $Y=E_{xy}^{[t]}$, choose regular $b\in O$ outside $\{x,y\}$. Since $b\ne y$, the preceding formula gives $Ye_b=0$, so $Yz_c=[Y,E_{cb}^{[0]}]e_b$. This is zero unless $y=c$. In that case it equals $E_{xb}^{[t]}e_b=0$, since admissibility forces $t\ge\nu_c>0$. Thus every coefficient kills $z_c$. Since $z_c$ is homogeneous, reconstruction and Proposition 2.2 show that $\C z_c$ is a graded trivial submodule. Graded simplicity and the presence of a nonzero regular weight force $z_c=0$. Consequently $V$ is invariant under all coefficients, and (4.1) gives
\[x^kF(D)e_a=F(a)e_{a+k}\qquad(k\ne0),\]
with $e_c=0$ at singular points. Proposition 2.2 and graded simplicity now give $M=V\simeq L_{\alpha,p}$, up to a grading shift, where $\alpha+\Z=O$.

A negative Cartan weight becomes positive in $M^\vee$, where the coefficient operators act by negative transposes. The positive case and Lemma 2.4 therefore give $M\simeq L_{\alpha,p}^\vee$. If zero is the only Cartan weight, coefficients with a regular endpoint vanish by their weights. Factoring through a regular point kills the remaining coefficients, and Proposition 2.2 makes the action trivial. Graded simplicity then gives $\dim M=1$. Lemma 4.3 establishes simplicity and the parameter identifications. In all cases $C$ acts by zero and every nonzero homogeneous component has dimension one.
\end{proof}
\section{Highest- and lowest-weight modules}
For $\lambda\in\g_0^*$ and $c\in\C$, let $L_p^+(\lambda,c)$ and $L_p^-(\lambda,c)$ be the unique graded-simple quotients of the highest- and lowest-weight Verma modules, respectively, with extremal vector $v$ in degree zero, $\g_0$-weight $\lambda$ and central charge $c$. Define the formal power series
\[\Delta_\lambda(z)=-\lambda(p(D)e^{zD}):=-\sum_{n\ge0}\lambda(p(D)D^n)\frac{z^n}{n!}.\]
The map $\lambda\mapsto\Delta_\lambda$ is a linear isomorphism from $\g_0^*$ onto $\C[[z]]$. Let $\E=\bigoplus_{\alpha\in\C}\C[z]e^{\alpha z}$ be the space of exponential polynomials and $\E_0=\{F\in\E:F(0)=0\}$. Set
\[K_p=\ker\bigl(p(\partial_z)|_{\C[[z]]}\bigr)=\bigoplus_{\alpha\in Z(p)} e^{\alpha z}\C[z]_{<\nu_\alpha}.\]
The scalar highest-weight criterion follows from the calculations of
Awata, Fukuma, Matsuo and Odake~\cite[Section~3, equations~(9)--(12)]{AFMO}
and the criterion of Kac--Radul~\cite[Theorem~4.2]{KR} for $\widehat\D$.
For $p(u)=u(u-1)\cdots(u-n+1)$, see Kac--Liberati~\cite{KL}.

\begin{proposition}
For every $c\in\C$, the module $L_p^+(\lambda,c)$ is quasifinite if and only if some $\phi\in\E_0$ satisfies
\[\Delta_\lambda(z)=p(\partial_z)\left(\frac{\phi(z)}{e^z-1}\right).\]
For fixed $c$, two elements $\phi,\phi'\in\E_0$ determine the same highest weight if and only if
\[\phi-\phi'\in(e^z-1)K_p.\]
All such quasifinite modules are simple, and their ungraded isomorphism classes are parametrized by $\C\times\bigl(\E_0/(e^z-1)K_p\bigr)$, with $(0,0)$ corresponding to the trivial module.
\end{proposition}
\begin{proof}
The highest-weight criterion is the case $N=1$ of Boyallian and
Meinardi~\cite{BM}. In this case their centrally extended matrix
differential-operator algebra $W_{\infty,p}^{N}$ is $\G_p$, with the
same grading and cocycle.

For $0\ne w\in L_p^+(\lambda,c)$, let $w_j$ be the lowest nonzero
homogeneous component of $w$. By graded simplicity, some
$a\in U(\G_p)_{-j}$ sends $w_j$ to the highest-weight vector $v$.
Since the module is supported in nonpositive degrees, $aw=v$.
Thus $L_p^+(\lambda,c)$ is simple. By the PBW theorem, any homogeneous
vector of negative degree killed by the positive part generates a
proper submodule. As the positive part is graded, its common kernel
is $\C v$. Hence an ungraded module isomorphism preserves the character
$(\lambda,c)$.

The kernel of the map
\[
 \E_0\longrightarrow\C[[z]],\qquad
 \phi\longmapsto p(\partial_z)\left(\frac{\phi}{e^z-1}\right)
\]
is $(e^z-1)K_p$, since $K_p\subseteq\E$. This gives the asserted
parameter space, with the zero character giving the trivial module.
\end{proof}

By Lemma 2.4, $L_p^-(\lambda,c)$ is quasifinite if and only if $L_p^+(-\lambda,-c)$ is quasifinite, in which case
\[L_p^-(\lambda,c)\cong\bigl(L_p^+(-\lambda,-c)\bigr)^\vee.\]
The same argument, with the grading reversed, proves simplicity and gives the corresponding isomorphism criterion. Thus the same parameter space describes the lowest-weight family.
\begin{proof}[Proof of Theorem 1.1]
By Theorems 1.2 and 1.3, each graded-simple quasifinite module with neither a highest nor a lowest weight is isomorphic to $L_{\alpha,p}$ or $L_{\alpha,p}^\vee$. Lemma 4.3 gives their simplicity and identifies their parameters. Proposition 5.1 and restricted duality give the highest- and lowest-weight families.

If the positive part of $\G_p$ kills a nonzero vector in a graded-simple module $M$, it kills each homogeneous component of that vector. Any nonzero component $w_j\in M_j$ generates $M$ by graded simplicity, and PBW gives $M_i=0$ for $i>j$. A nonzero vector killed by the negative part similarly gives a lower bound on the support. Since $L_{\alpha,p}$ and $L_{\alpha,p}^\vee$ have cofinite support in $\Z$, neither can be isomorphic, even as an ungraded module, to a highest- or lowest-weight module. A graded-simple quasifinite module with both a highest and a lowest weight has finite support, hence is finite-dimensional and trivial by Proposition 2.2. Taking $C=0$ gives the classification for $\g_p$.
\end{proof}

\section*{Acknowledgments}
The authors are grateful to OpenAI Codex for assistance in reviewing the
mathematical arguments and revising the manuscript. The authors take full
responsibility for verifying the proofs and for the final exposition.

\end{document}